\documentclass[11pt,letterpaper]{article}
\usepackage[T1]{fontenc}
\usepackage{amsmath,amssymb,amsthm}
\usepackage[margin=1.05in]{geometry}
\usepackage{microtype}
\usepackage{xcolor}
\definecolor{paperlink}{RGB}{0,0,114}
\usepackage[colorlinks,allcolors=paperlink]{hyperref}

\newtheorem{theorem}{Theorem}[section]
\newtheorem{lemma}[theorem]{Lemma}
\newtheorem{proposition}[theorem]{Proposition}
\newtheorem{remark}[theorem]{Remark}
\newtheorem{definition}[theorem]{Definition}

\newcommand{\R}{\mathbb R}
\newcommand{\dd}{\mathrm d}
\newcommand{\avg}[2]{\langle #1\rangle_{#2}}
\DeclareMathOperator{\Div}{div}
\DeclareMathOperator{\dist}{dist}

\newcommand{\Hp}{\mathcal H_{\mathrm{par}}}

\newcommand{\Si}{\mathcal S_{\mathrm{int}}}
\newcommand{\Sb}{\mathcal S_{\partial}}

\newcommand{\arxiv}[1]{\href{https://arxiv.org/abs/#1}{arXiv:\,\texttt{#1}}}
\newcommand{\ep}{\varepsilon}

\title{ Minkowski dimensions of boundary singular point set of 3D Navier--Stokes equations at half-space or bounded $C^{1,1}$ domain at most are one}
\author{ Yi Lu, Rongrong Chi,  Wei Ren\footnote{Corresponding author, email:
		renwei4321@163.com.}}
\date{ College of Mathematics and Information Science, Hebei
	University, Baoding, 071002, PR China.}

\begin{document}
\maketitle

\begin{abstract}
In this paper, we study the upper-bound of Minkowski  (upper-box counting) dimensions of  boundary singular set of suitable weak solutions to three-dimensional Navier--Stokes equations. 
We first establish some sort of weighted integrability for the gradient of pressure. With the help of weighted estimates on pressures, in the half space case, we prove the upper-bound of Minkowski dimensions of  boundary singular set is at most one; in the bounded $C^{1,1}$ domain case, we prove inside any compact subsets of $C^{1,1}$ boundary , boundary singular set has parabolic upper box dimension at most one. In boundary singular case, this gives a positive answer to the  question of whether the  upper bound of Minkowski(upper-box counting) dimension of singular point set of 3D Navier-Stokes equations can lower to 1 as Hausdorff dimension. 

\end{abstract}

\section{Introduction}

Let~$\Omega\subset\R^3$ be a domain and~$T>0$. We consider the 3D-unforced Navier--Stokes equations
\begin{equation}\label{eq:NS}
	\partial_tu-\Delta u+(u\cdot\nabla)u+\nabla\pi=0,\qquad
	\Div u=0,\qquad u|_{\partial\Omega}=0, \qquad u|_{t_0}=u_0, 
\end{equation}
on~$\Omega\times(0,T)$.
Here $u: \R^3\times[-T,+\infty)\to\R^3$ is the velocity and $\pi$ is the
pressure. 
A point $z=(x,t)$ is said to be regular if $u$ is H\"older continuous at a neighborhood of $z$.
Otherwise, it is called singular. 

On September 8, 2026, OpenAI Company announced that an internal frontier model had constructed a proof that the three-dimensional incompressible N-S equations, under a smooth external force, can develop a singularity in finite time. The preprint was published on GitHub runs and was accompanied by a Lean formalization. On November 20, 2026, Buckmaster and Alpöge (with heavy assistance from Claude) released a  preprint plus a Lean 4 formalization package claiming to prove that, with no external force, smooth solutions of the 3D N-S equations blow up in finite time. But, by now, the correctness of this proof has not been independently confirmed, and some of the key numerical verification material (involving high-precision interval arithmetic) has not yet been fully released.

Let $\mathcal{S}_{int}$ and $\mathcal{S}_{\partial}$ denote the possible interior and boundary singular points of suitable weak solutions to the 3D Navier--Stokes equations, respectively. $\dim_{H}(S)$ and $\dim_{B}(S)$ denote the Hausdorff dimension and Minkowski (box-counting) dimension of a set $S$, respectively.
The relationship between Hausdorff dimension and  Minkowski dimension is that the former  is  no greater than the latter, refer to \cite{[Falconer]}.

Scheffer's early work introduced Hausdorff measure into the study of singular sets of weak solutions \cite{scheffer77}. Caffarelli, Kohn and Nirenberg \cite{ckn} proved in 1982 that
\begin{equation}\label{eq:CKN}
\Hp^1(\Si)=0,\qquad \dim\Si\le1.
\end{equation}
Here  $\Hp^s$ denote $s$-dimension Hausdorff measure. Lin gave an alternative proof based on compactness and decay \cite{lin98}. Choe and Lewis \cite{choelewis} used generalized Hausdorff measures to study logarithmic refinements at the critical power one . Ren, Wang and Wu \cite{renwangwu} studied this question alongside the upper box dimension. Lei and Ren \cite{leiren} proved \(\Hp^h(\Si)=0\) for the gauge \(h(r)=r|\log r|\) in their framework of local suitable weak solutions, including the forced case with \(f\in L^q_{x,t}\) and \(q>5/2\). The measure \(\Hp^h\) assigns cost \(h(r)\) to a covering ball of radius \(r\). Since \(r|\log r|=o(r^s)\) for every \(s<1\), this refinement remains at the critical Hausdorff power one.

\vspace{0.2cm}              

The single-scale criterion involving \(L^3\) velocity and \(L^{3/2}\) pressure gives a baseline upper box bound of \(5/3\) when \(u\in L^{10/3}\) and \(p\in L^{5/3}\) locally, see Robinson and Sadowski \cite{robinsonsadowski}. Kukavica \cite{kukavica} improved this bound to \(135/82\) in 2009 by refining the parabolic covering estimate. Kukavica and Pei \cite{kukavicapei} obtained \(45/29\) in 2012 by parabolic box counting in bounded space--time regions . Koh and Yang \cite{kohyang} reduced the bound to \(95/63\) in 2016, combining a single-scale smallness condition with iteration across scales.
Later improvements relied increasingly on local pressure estimates and stronger regularity criteria. In 2017, Wang and Wu \cite{wangwu} obtained \(360/277\) by incorporating the pressure gradient and improving the pressure decay estimate. Ren, Wang and Wu \cite{renwangwu} reduced the bound to \(975/758\) in 2018 using a strengthened single-scale criterion. He, Wang and Zhou obtained \(2400/1903\) in 2019 with an improved mixed-norm criterion \cite{hewangzhou}. Also in 2019, Wang and Yang \cite{wang-yang} combined a mixed-norm criterion with local energy estimates to reach \(7/6\).  Very recently, the preprint \cite{luchiren} of Lu, Chi and Ren states the bound \(15/13\), they split the velocity into its spatial mean and its fluctuation, refine the local kinetic energy estimate, and then apply an interior single-scale criterion.

\vspace{0.2cm}              

As for flat boundary singular point set, Scheffer \cite{scheffer82} studied boundary partial regularity for suitable weak solutions in a half-space . In 2002, Seregin \cite{seregin02} established two regularity criteria at flat boundary points, hence obtained $\Hp^1(\Sb)=0.$
Gustafson, Kang and Tsai \cite{gkt} developed flat-boundary criteria in mixed space--time norms of the velocity or pressure. Their results include one-dimensional parabolic Hausdorff nullity in a setting that allows Morrey-class forcing . Choe \cite{choe15} obtained a logarithmic refinement of the Hausdorff measure estimate for the boundary singular set.  Choe and Yang \cite{choe-yang} obtained a local parabolic upper box dimension bound of~$3/2$ for the boundary singular set. Wang and Yang ~\cite{wang-yang} improved the bound to~$10/9$ using a one-scale boundary criterion. By now, this is the lowest upper bound of Minkowski dimension of boundary singular set  at the flat boundaries.

\vspace{0.2cm}

For curved boundaries, under the assumptions of Seregin, Shilkin and Solonnikov's single-scale criterion \cite[Theorem~1.1]{sss}, the threshold and the range of radii can be chosen uniformly on a compact \(C^2\) wall patch. If this density is integrable on a fluid-side neighborhood of \(K\), the covering argument  gives parabolic upper box dimension bound of~$3/2$ for intersection of  the boundary singular set and $K$.

\vspace{0.2cm}

 In this paper, we obtain  the parabolic Minkowski (upper box) dimension of boundary singular set bound~$1$ at half-space or on any compact subsets of  ~$C^{1,1}$  boundary.

\begin{definition} (Suitable weak solution)

Let~$\Omega$ be $\R^3_+$ or bounded domain with~$C^{1,1}$ boundary.	A  pair $(u, \pi)$  is called a suitable weak solution to the Navier--Stokes equations \eqref{eq:NS} if the following conditions are satisfied:
	\begin{enumerate}
		\item \label{eq:energy-class}
		$u\in L^\infty([0,T);L^2 (\Omega))\cap L^2([0,T);H^1 (\Omega)),
		\quad \pi\in L^{q_0} (\Omega \times(0,T))$;
		\item
		$(u, \pi)$~solves \eqref{eq:NS} in the sense of distributions;
		\item
		 For nonnegative smooth test functions $\phi$ supported away from the artificial lateral boundary and the initial time and almost every $t$, the following local energy inequality holds:
		\begin{equation}\label{eq:LEI}
			\begin{aligned}
				&\int_{\Omega} |u(x,t)|^2\phi(x,t)\dd x
				+2\int_{-T}^{t}\!\int_{\Omega} |\nabla u|^2\phi\dd x\dd s\\
				&\quad\le
				\int_{-T}^{t}\!\int_{\Omega} |u|^2(\partial_s\phi+\Delta\phi)\dd x\dd s
				+\int_{-T}^{t}\!\int_{\Omega} (|u|^2+2\pi)
				u\cdot\nabla\phi\dd x\dd s.
			\end{aligned}
		\end{equation}
	\end{enumerate}
\end{definition}

For a  boundary point $x_0 \in \partial\Omega$ and boundary space-time point $z_0=(x_0,t_0)$, $t_0\in I$, define
\begin{equation*}
 D_r(x_0)=\Omega\cap B_r(x_0),\qquad I_r(t_0)=(t_0-r^2,t_0),\qquad
 \tilde{Q}_r(z)=D_r(x_0)\times I_r(t_0)\,.
\end{equation*}
 When $\Omega=\R^3_+$, for~$z=(x,t)\in\partial\R^3_+\times (0,T)$, set
\begin{equation*}
	B_r^+(x)=B_r(x)\cap {\R^3_+},\qquad Q_r^+(z)=B_r^+(x)\times(t-r^2,t)\,.
\end{equation*}

In particular,
$D_r=D_r(0), ~ \tilde{Q}_r=\tilde{Q}_r(0,0),  ~ B_r^+=B_r^+(0), ~ Q_r^+=Q_r^+(0,0)$.

\vspace{0.2cm}

Write~$[p]_{r,z_0}(t)=|D_r(x_0)|^{-1}\int_{D_r(x_0)}p(x,t)\,\dd x$ for the spatial mean, and omit the center in this notation when it is fixed. Throughout,~$L_t^q L_x^p (D\times I)$ denotes~$L^q(I;L^p(D))$.

\vspace{0.2cm}

 For~$z=(x,t)$ and~$\zeta=(y,s)$, define the parabolic distance as
\begin{equation*}
	d_p(z,\zeta)=\max\{|x-y|,|t-s|^{1/2}\}\,.
\end{equation*}
Write~$N_p(F,r)$ for the least number of open~$d_p$-balls of radius~$r$ that cover~$F$. For nonempty bounded~$F$, its parabolic Minkowski (upper box counting) dimension is defined as 
\begin{equation*}
	\dim_{B}F=\limsup_{r\to0}
	\frac{\log N_p(F,r)}{\log(1/r)}\,.
\end{equation*}

\begin{theorem}\label{thm:main-flat}
	Whenever $\Omega=\R^3_+$, $\partial \Omega$ is flat coordinate plane. From the known decay result, we know the singular boundary set $S_\partial$ is contained in a compact set $K$. In this case, 
	 $$\dim_{B} S_\partial \le1.$$
	More precisely, for every~$1<q<\min\{q_0,5/4\}$,
\begin{equation}\label{eq:little-o}
	\lim_{r\to 0} r^q N_p(S_\partial,r)=0\,.
\end{equation}
\end{theorem}

\begin{theorem}\label{thm:main-curved}
  Whenver $\Omega$ is the bounded domain with $\partial \Omega \in C^{1,1}$,  let~$K\subset\partial\Omega \times(0,T)$ be any compact subset, we have 
  $$\dim_{B}(S_\partial\cap K) \le 1.$$
  	More precisely, for every~$1<q<\min\{q_0,5/4\}$,
  	\begin{equation}\label{eq:coverlimit}
  	\lim_{r\to 0}r^q N_p(S_\partial\cap K, r)=0\,.
  \end{equation}
\end{theorem}

\section{Preliminaries}

\subsection{Geometry of the cylinder sections}

After translation and rotation into tangent-plane coordinates, the wall near a center is~$x_3=\varphi(x')$, with~$\varphi(0)=0$, $\nabla\varphi(0)=0$, and fluid above the graph. Under scaling by~$r$ the graph becomes~$\varphi_r(y')=r^{-1}\varphi(ry')$. On the disk~$|y'|<2$,
\begin{equation}\label{eq:geometry}
 \|\nabla\varphi_r\|_\infty+\|D^2\varphi_r\|_\infty\le C r\,\mathrm{Lip}(\nabla\varphi)\,.
\end{equation}
We use the resulting scale-uniform Sobolev and Poincar\'e estimates on the ball intersections. To see this, on a normalized section let~$\Phi(y)=(y',y_3+\varphi_r(y'))$. For unit directions~$\omega$ in the closed upper hemisphere and~$a\le3/2$, one has
\begin{equation*}
 \frac{\dd}{\dd \rho}|\Phi(\rho\omega)|^2=2\rho(1+O(\|\nabla\varphi_r\|_\infty))\,.
\end{equation*}
Thus~$|\Phi(\rho(\omega)\omega)|=1$ determines a unique radius~$\rho(\omega)\in(1/2,3/2)$. The radial derivative is uniformly bounded from below there, and~$\Phi$ is uniformly Lipschitz, so comparison of the equations for two directions shows that~$\rho$ is uniformly Lipschitz. The map~$y\mapsto\Phi(\rho(y/|y|)y)$ sends the unit half-ball onto the normalized fluid section, including its flat face onto the wall. On the equator it parametrizes the intersection of the wall and sphere by a circle, as required in~\cite[Section~2.2]{chen-liang-tsai}. The radial map and its inverse are uniformly Lipschitz by the bounds on~$\rho$ and the inequality~$\min(a,b)|\omega-\nu|\le2|a\omega-b\nu|$. Transporting the half-ball inequalities gives, in particular, for a unit section~$D_1$ and a velocity with zero trace on the wall portion,
\begin{equation}\label{eq:poincare}
 \|v\|_{L^2(D_1)}+\|v\|_{L^6(D_1)}\le C\|\nabla v\|_{L^2(D_1)}\,.
\end{equation}
The pressure inequalities use the mean~$\avg{p}{D}$ over the fluid section. For any spatial constant~$c$ and~$1\le b<\infty$, the estimate
\begin{equation}\label{eq:mean}
 \|p-\avg{p}{D}\|_{L^b(D)}\le 2\|p-c\|_{L^b(D)}
\end{equation}
follows from H\"older's inequality and also permits changing the pressure mean after restriction to a smaller cylinder.

Write~$d(x)=\dist(x,\partial\Omega)$. On a smaller graph neighborhood,~$d(x)$ is comparable on the fluid side to~$x_3-\varphi(x')$. The upper bound follows by vertical projection onto the graph. For any point~$y$ on the graph,
\begin{equation*}
 x_3-\varphi(x')\le |x_3-y_3|+\|\nabla\varphi\|_\infty|x'-y'|\,,
\end{equation*}
which gives the lower bound on taking the infimum. For points sufficiently close to the wall in the smaller neighborhood, the nearest boundary point lies in the graph patch.

\subsection{ Stokes estimates near the boundary}

Let $\Omega$ be $\R^3,~\R^3_+$ or bounded domain with $C^{1,1}$ boundary. For a no-slip Stokes pair~$(v,p)$ with force~$g$, we use the curved $C^{1,1}$ boundary estimate of Chen, Liang, and Tsai~\cite[Theorem~1.1]{chen-liang-tsai}. 
\begin{lemma}\label{lem:stokes-q-p}
For~$1<q,p<\infty$ and nested concentric cylinders with fixed radii~$r'<r$ in normalized coordinates, suppose that~$(v,p)$ satisfies
\begin{equation*}
	\partial_t v-\Delta v+\nabla \pi=g,\qquad \Div v=0\quad\text{in }\tilde{Q}_r,\qquad
	v|_{\partial\Omega}=0\,,
\end{equation*}
in the sense of distributions and traces. If~$v,\nabla v,p\in L^q(\tilde{Q}_r)$ and~$g\in L_t^qL_x^m(\tilde{Q}_r)$, then
\begin{align}
	&\|\partial_t v\|_{L_t^qL_x^p(\tilde{Q}_{r^\prime})}+\|\nabla^2v\|_{L_t^qL_x^p((\tilde{Q}_{r^\prime})}
	+\|\nabla \pi\|_{L_t^qL_x^p((\tilde{Q}_{r^\prime})}\notag\\
	&\qquad\le C_{q,p}\bigl(\|g\|_{L_t^qL_x^p((\tilde{Q}_r)}+\|\nabla v\|_{L_t^qL_x^p((\tilde{Q}_r)}
	+\|\pi\|_{L_t^qL_x^p((\tilde{Q}_r)}\bigr)\,.
 \label{eq:stokeslocal}
\end{align}
\end{lemma}

In the spacial $\R^3$ or $\R^3_+$ case, above estimates reduce to the more simple form
\begin{align}\label{eq:global-stokes}
	&\|\partial_t v\|_{L_t^qL_x^p(\R^3\times (0,T))}+\|\nabla^2v\|_{L_t^qL_x^p((\R^3\times (0,T))}
	+\|\nabla \pi\|_{L_t^qL_x^p((\R^3\times (0,T))}\notag\\
	&\qquad\le C_{q,p} \|g\|_{L_t^qL_x^p((\R^3\times (0,T))} \,.
\end{align}
or
\begin{align}\label{eq:half-space-stokes}
	&\|\partial_t v\|_{L_t^qL_x^p(\R^3_+\times (0,T))}+\|\nabla^2v\|_{L_t^qL_x^p((\R^3_+\times (0,T))}
	+\|\nabla \pi\|_{L_t^qL_x^p((\R^3_+\times (0,T))}\notag\\
	&\qquad\le C_{q,p} \|g\|_{L_t^qL_x^p((\R^3_+\times (0,T))} \,.
\end{align}

An immediate consequence of~\eqref{eq:stokeslocal} is the following spatial gain for  Stokes pairs. 

\begin{lemma}\label{lem:gain-stokes}
	Let~$1<p\le m<\infty$ and suppose that~$(v,p)$ satisfies
	\begin{equation*}
		\partial_t v-\Delta v+\nabla p=g,\qquad \Div v=0\quad\text{in }Q_1^+,\qquad
		v|_{x_3=0}=0\,,
	\end{equation*}
	in the sense of distributions and traces. If~$v,\nabla v,p\in L^q(Q_1^+)$ and~$g\in L_t^qL_x^m(Q_1^+)$, then
	\begin{align}
		&\|\partial_t v\|_{L_t^qL_x^m(\tilde{Q}_{r^\prime})}+\|\nabla^2v\|_{L_t^qL_x^m((\tilde{Q}_{r^\prime})}
		+\|\nabla p\|_{L_t^qL_x^m((\tilde{Q}_{r^\prime})}\notag\\
		&\qquad\le C_{q,m}\bigl(\|g\|_{L_t^qL_x^m((\tilde{Q}_r)}+\|\nabla v\|_{L_t^qL_x^p((\tilde{Q}_r)}
		+\|p\|_{L_t^qL_x^p((\tilde{Q}_r)}\bigr)\,.
		\label{eq:local-stokes}
	\end{align}
for every finite~$m\ge p$.
\end{lemma}
\begin{proof}
Indeed, after each application of~\eqref{eq:stokeslocal}, spatial Sobolev embedding raises the integrability of both~$v$ and~$p$ while the time exponent remains~$q$. One may decrease the reciprocal spatial exponent by at most~$1/6$ at each step until reaching~$m$. The full spatial~$W^{1,p}$ norm of velocity is available from the gradient estimate in~\cite[Theorem~1.1, equation~(1.5)]{chen-liang-tsai}, and pressure uses its existing~$L_x^p$ norm and the new gradient bound. Use finitely many nested radii between the prescribed outer and inner radii, and apply~\eqref{eq:stokeslocal} once more at exponent~$m$.
\end{proof}

\subsection{Stokes equations maximal weighted estimates}

For forced problems we use fixed bounded auxiliary~$C^{1,1}$ domains~$G$ that agree with~$\Omega$ on smaller graph patches. Such a domain is obtained by taking a smooth bounded model domain with a flat boundary disk, extending the graph function to the tangent plane with a tangential cutoff, and applying the shear~$(y',y_3)\mapsto(y',y_3+\varphi(y'))$. A finite family of these domains suffices. For a full-space~$A_p$ weight~$w$, Fr\"ohlich's resolvent and maximal regularity theorems~\cite[Theorems~1.1--1.2]{froehlich} on~$G$ give the zero-initial-value solution with zero Dirichlet trace and we have following weighted stokes estimates.

Define the weighted $L^p$-norm $\|u\|_{L_{w,x}^p(D)}$ as $\left( \int_D |u|^p w \dd x \right)^{1/p}$.
\begin{lemma}\label{lem:weight-stokes}
Let $\Omega$ be $\R^3,~\R^3_+$ or bounded domain with $C^{1,1}$ boundary.For~$1<q,p<\infty$ and nested concentric cylinders with fixed radii~$r'<r$ in normalized coordinates, suppose that~$(v,p)$ satisfies
\begin{equation*}
	\partial_t v-\Delta v+\nabla \pi=g,\qquad \Div v=0\quad\text{in }\tilde{Q}_r,\qquad
	v|_{\partial\Omega}=0\,,
\end{equation*}
in the sense of distributions and traces. If~$\nabla v, \, \pi, \, g\in L_t^qL_{w,x}^p(\tilde{Q}_r)$, then
\begin{align}\label{eq:local-weight-stokes}
	&\|\partial_t v\|_{L_t^qL_{w,x}^p(\tilde{Q}_{r^\prime})}+\|\nabla^2v\|_{L_t^qL_{w,x}^p(\tilde{Q}_{r^\prime})}
	+\|\nabla \pi\|_{L_t^qL_{w,x}^p(\tilde{Q}_{r^\prime})}\notag\\
	&\qquad\le C_{q,p}\bigl(\|g\|_{L_t^qL_{w,x}^p((\tilde{Q}_r)}+\|\nabla v\|_{L_t^qL_{w,x}^p(\tilde{Q}_r)}
	+\|\pi\|_{L_t^qL_{w,x}^p(\tilde{Q}_r)}\bigr)\,.
\end{align}
In the whole space case, above estimates reduce to 
\begin{align}\label{eq:global-weight-stokes}
	&\|\partial_t v\|_{L_t^qL_{w,x}^p(\R^3\times(0,T))}+\|\nabla^2v\|_{L_t^qL_{w,x}^p(\R^3\times(0,T)))}
	+\|\nabla \pi\|_{L_t^qL_{w,x}^p(\R^3\times(0,T)))}\notag\\
	&\qquad\le C_{q,p} \, \|g\|_{L_t^qL_{w,x}^p(\R^3\times(0,T))}\,.
\end{align}
Furthermore, if $g\in L_t^qL_{w,x}^m(Q_r^+)$,  for any $p\le m<\infty$, then
\begin{align}\label{eq:gain-weight-stokes}
	&\|\partial_t v\|_{L_t^qL_{w,x}^m(\tilde{Q}_{r^\prime})}+\|\nabla^2v\|_{L_t^qL_{w,x}^m(\tilde{Q}_{r^\prime})}
	+\|\nabla \pi\|_{L_t^qL_{w,x}^m(\tilde{Q}_{r^\prime})}\notag\\
	&\qquad\le C_{q,m}\bigl(\|g\|_{L_t^qL_{w,x}^p((\tilde{Q}_r)}+\|\nabla v\|_{L_t^qL_{w,x}^p(\tilde{Q}_r)}
	+\|\pi\|_{L_t^qL_{w,x}^p(\tilde{Q}_r)}\bigr)\,.
\end{align}
\end{lemma}

\begin{proof}
Write~$X=L^q(\Omega,w\,\dd x)^3$ and let~$X_\sigma$ be the closure in~$X$ of compactly supported smooth solenoidal fields. Let~$\mathbb P_w$ be the bounded Helmholtz projection onto~$X_\sigma$ and~$A_w=-\mathbb P_w\Delta$ the Dirichlet Stokes operator. Its domain is the subspace of~$W^{2,q}(\Omega,w\,\dd x)^3\cap X_\sigma$ with zero trace. By the weighted maximal regularity theorem of Fr\"ohlich~\cite[Theorem~1.2]{froehlich}, with both exponents equal to~$q$, the problem
\begin{equation*}
	\partial_t v+A_wv=\mathbb P_w g,\qquad v(0)=0
\end{equation*}
has a solution with~$\partial_t v,A_wv\in L^q((0,T);X)$. Integrating~$\partial_t v$ from the initial time gives~$\|v\|_{L^q((0,T);X)}\le T\|\partial_t v\|_{L^q((0,T);X)}$. The domain characterization and the closed graph theorem yield
\begin{equation*}
	\|v\|_{W^{2,q}(\R^3_+,w\,\dd x)}\le C_{q,w}\bigl(\|v\|_X+\|A_wv\|_X\bigr)
	\quad\text{for almost every time}\,.
\end{equation*}
The second-derivative bound also follows directly from the half-space resolvent estimate at parameter~$1$ applied to~$(1+A_w)v$~\cite[Theorem~1.1]{froehlich}. In particular, $v\in L^q(0,T;W^{2,q}(\Omega,w\,\dd x)^3)$.

To recover this form, let~$\mathbb P_w$ be the weighted Helmholtz projection and~$A_w=-\mathbb P_w\Delta$ the Dirichlet Stokes operator. Solve~$\partial_t v+A_wv=\mathbb P_wg$. Maximal regularity bounds~$\partial_t v$ and~$A_wv$, and integrating from the zero initial value bounds~$v$ on a bounded time interval. The domain and graph norm bound give the weighted~$W^{2,p}$ estimate. The pressure gradient is~$(\mathrm{Id}-\mathbb P_w)(g+\Delta v)$. Hence the estimate holds for time intervals of bounded length, by extending the force by zero after the end of a shorter interval.

Recover the pressure by
\begin{equation}\label{eq:forced-pressure}
	\nabla \pi=(\mathrm{Id}-\mathbb P_w)(g+\Delta v)
	=g+\Delta v-\partial_t v\in L^q(0,T;X)\,.
\end{equation}
The complementary Helmholtz projection takes values in gradients. On each bounded half-ball~$D$ centered on the boundary, the weight is bounded from below by a positive constant. The restriction of~$\nabla \pi$ therefore belongs to~$L^q(I;L^q(D)^3)$. On~$D$ choose the unique potential with zero spatial mean. By Poincar\'e's inequality the inverse of the gradient on mean-zero potentials is bounded, so this choice gives a measurable representative~$\pi\in L^q(I;W^{1,q}(D))$. The pair~$(v,\pi)$ solves the forced Stokes system and~$v$ has zero trace on the boundary.
\end{proof}

\subsection{Subcritical $\varepsilon$--regularity}
In order to prove Theorem \ref{thm:main-curved},  we need the interior case of Albritton, Barker, and Prange's ~\cite[Proposition~3.1]{albritton-barker-prange} with zero drift.
\begin{lemma}\label{subcritical-reqularity}
	Let $\xi=(\xi_x,\xi_t)$ and $\zeta=(\zeta_x,\zeta_t)$ satisfy
	\[
	\zeta_x = 2-\delta_x,\qquad \zeta_t = 1+\delta_t, \qquad
	\frac{3}{\zeta_x}+\frac{2}{\zeta_t} = \frac{7}{2}-\delta_0,
	\]
	\[
	\frac{1}{\xi_x}+\frac{1}{\zeta_x}=1,\qquad \frac{1}{\xi_t}+\frac{1}{\zeta_t}=1, \qquad
	\frac{3}{\xi_x}+\frac{2}{\xi_t} = \frac{3}{2}+\delta_0,
	\]
	for some fixed $0<\delta_x,\delta_t,\delta_0\ll 1$.
	
	There exist $\varepsilon_1, \bar{\alpha} > 0$ satisfying the following property.
	If $(v,q)$ is a suitable weak solution of the  Navier--Stokes equations  on $\tilde{Q}_1$ in the sense of Definition~2.2 satisfying
	\begin{equation}
		\|v\|_{L_t^{\xi_t} L_x^{\xi_x}(\tilde{Q}_1)} + \|q\|_{L_t^{\zeta_t} L_x^{\zeta_x}(\tilde{Q}_1)}\le \varepsilon_1, \tag{3.1}
	\end{equation}
	then $v \in C^{\bar{\alpha}}_{\mathrm{par}}(Q_{1/2})$ and
	\begin{equation}
		\|v\|_{C^{\bar{\alpha}}_{\mathrm{par}}(Q_{1/2})} \lesssim \|v\|_{L_t^{\xi_t} L_x^{\xi_x}(Q_1)} + \|q\|_{L_t^{\zeta_t} L_x^{\zeta_x}(Q_1)}. \tag{3.2}
	\end{equation}
\end{lemma}

\section{flat boundary case}

Let~$\Omega=\R^3_+=\{x\in\R^3:x_3>0\}$, in this case, $\partial\Omega=\partial\R^3_+=\{x\in\R^3:x_3=0\}$,

For a cylinder~$B^+\times I$, the notation~$L_t^\lambda L_x^\kappa$ means~$L^\lambda(I;L^\kappa(B^+))$. Set~$q_0=\min\{\lambda_0,\kappa_0^*\}>1$. Hölder's inequality in space and time gives~$\pi\in L^{q_0}$ on every bounded half-cylinder with time interval contained in~$(0,T)$.

Fix~$1<q<\min\{q_0,5/4\}$ and set
\begin{equation}\label{eq:weight}
	\alpha=5-4q\in(0,1),\qquad w(x)=x_3^{-\alpha}\quad(x\in\R^3_+)\,.
\end{equation}
For a spatial region~$D$ of finite positive measure, write~$\avg{h}{D}(t)=|D|^{-1}\int_Dh(x,t)\,\dd x$.

\medskip

We first prove the following weighted integrability for pressures, which plays key roles in the proof of Theorem \ref{thm:main-flat}.
\begin{lemma}\label{lem:weighted-pressure}
We have
	\begin{equation}\label{eq:pressure-weight}
		\int_0^T\!\!\!\int_{\R^3_+}  x_3^{-\alpha} |\nabla\pi|^q\,\dd x \,\dd t<\infty\, ,
	\end{equation}
where $\alpha=5-4q$.
\end{lemma}

\begin{proof}
	 Apply the one-dimensional Hardy inequality along lines normal to the boundary, then integrate in the tangential variables and in time. This gives
	\begin{equation*}
		\int_0^T\!\!\!\int_{\R^3_+}\frac{|u|^2}{x_3^2}\,\dd x\,\dd t
		\le 4\int_0^T\!\!\!\int_{\R^3_+}|\partial_3 u|^2\,\dd x\,\dd t<\infty\,.
	\end{equation*}
     Cauchy--Schwarz inequality yields
	\begin{equation*}
		\|x_3^{-1} (u\cdot\nabla u)\|_{L^1(\R^3_+\times(0,T))}
		\le \|x_3^{-1}u\|_{L^2(\R^3_+\times(0,T))}\|\nabla u\|_{L^2(\R^3_+\times(0,T))}<\infty\,.
	\end{equation*}
	Also, $\|u(t)\|_{L^{10/3}((\R^3_+)}\le \|u(t)\|_{L^2((\R^3_+)}^{2/5}\|u(t)\|_{L^6(\R^3_+)}^{3/5}$. Raising to the power~$10/3$ and integrating in time uses the energy bound for~$\|u\|_{L_t^\infty L_x^2}$ and the Sobolev bound for~$\|u\|_{L_t^2L_x^6}$. Hence~$u\in L^{10/3}(\R^3_+\times(0,T))$, and Hölder's inequality with~$\nabla u\in L^2(\R^3_+\times(0,T))$ gives~$f\in L^{5/4}(\R^3_+\times(0,T))$. Since~$q=\alpha+(1-\alpha)5/4$, we obtain
	\begin{equation}\label{eq:weighted-force}
		\int_0^T\!\!\!\int_{\R^3_+} x_3^{-\alpha}|u\cdot\nabla u|^q\,\dd x\,\dd t
		\le
		\left(\int_0^T\!\!\!\int_{\R^3_+}\frac{|u\cdot\nabla u|}{x_3}\,\dd x\,\dd t\right)^\alpha
		\left(\int_0^T\!\!\!\int_{\R^3_+} |u\cdot\nabla u|^{5/4}\,\dd x\,\dd t\right)^{1-\alpha}<\infty\,.
	\end{equation}
	
	Let $g=-u\cdot\nabla u$, applying weighted stokes estimates \eqref{eq:global-weight-stokes} in $\R^3_+$ with weight $w= x_3^{-\alpha}$, we obtain
\begin{align*}
	\int_0^T\!\!\!\int_{\R^3_+}  x_3^{-\alpha} |\nabla\pi|^q\,\dd x \,\dd t \le C_q 	\int_0^T\!\!\!\int_{\R^3_+} x_3^{-\alpha}|u\cdot\nabla u|^q\,\dd x\,\dd t <\infty.
\end{align*}
	The classical results indicate $|x_3|^{-\alpha}$ is an $A_q$ weight in $\R^3$, whenever $-1<-\alpha<q-1$. The even extension implies $ x_3^{-\alpha}$  also is an $A_q$ weight in $\R^3_+$,  whenever $-1<-\alpha<q-1$. 
\end{proof}

\medskip

Let~$\kappa$ and~$\kappa^*$ be given by
\begin{equation}\label{eq:exponents}
	\frac2q+\frac3\kappa=4,\qquad \frac1{\kappa^*}=\frac1\kappa-\frac13\,.
\end{equation}
We will use the following specialization of the boundary criterion of Wang and Yang~\cite[Theorem~2.5, equation~(2.6)]{wang-yang}. 
\begin{lemma}\label{lemma:wang-yang}
For a boundary suitable weak solution~$(u,\pi)$ in~$Q_1^+$ with the exponents~$(q,\kappa,\kappa^*)$, the origin is regular if
\begin{equation}\label{eq:wang-yang}
	\|\nabla u\|_{L^2(Q_1^+)}
	+\|\nabla \pi\|_{L_t^qL_x^{\kappa}(Q_1^+)}
	<\varepsilon_q
\end{equation}
for some threshold~$\varepsilon_q>0$. 
\end{lemma}
The choice~$L^2$ for the velocity gradient has parabolic exponent~$2/2+3/2=5/2$, in the range of their theorem. The time exponent~$q$ is fixed when the criterion is applied.

\medskip

Now, we intend to prove a crucial lemma involving one-scale regularity criterion, which is the key part of proof of Theorem \ref{thm:main-flat}.

\begin{lemma}\label{lem:mass}
	There is~$\varepsilon_{q}>0$, depending only on~$q$, and $r_0<1$ such that,  for any~$z\in \partial\R^3_+\times (0,T)$ and~$0<r<r_0$,
	\begin{equation}\label{eq:criterion}
		\iint_{Q_z^+(2r)}
		\bigl(|\nabla u|^2+|u|^{\frac{5}{3}}+w|\nabla\pi|^q\bigr)\,\dd x\,\dd t\ \le \varepsilon^*_{q} r^q
		\quad\Longrightarrow\quad z\text{ is regular}\,.
	\end{equation}
\end{lemma}

\begin{proof}
By the translation, we suppose $z=(0,0)$. 
From condition \eqref{eq:criterion}, it directly derives that
	\begin{equation}\label{eq:scaled-energy}
		\|\nabla u\|_{L^2(Q_r^+)}\le \varepsilon^{1/2}r^{(q-1)/2}\le \varepsilon^{1/2},  \quad \text{since} ~ q>1.
	\end{equation}

	Set
	\begin{equation*}
		\theta=\frac5q-4,\qquad \frac1s=\frac{3(1-\theta)}{10}+\frac{\theta}{2}\,,\qquad
		\frac1m=\frac{3(1-\theta)}{10}+\frac{\theta}{6}\,.
	\end{equation*}
	Here~$0<\theta<1$, since $1<q<\frac54$,~ $1/q=1/s+1/2$, and
	$1/\kappa=1/m+1/2$ by~\eqref{eq:exponents}. On~$B_1^+$ the trace of~$u$ vanishes on the flat face, a boundary portion of positive area. Poincar\'e's inequality with this trace condition and the Sobolev embedding give
	\begin{equation*}
		\|u(s)\|_{L^6(B_{2r}^+)}\le C\|\nabla u(s)\|_{L^2(B_{2r}^+)}
		\quad\text{for almost every }s\,.
	\end{equation*}
	Interpolate between the spatial~$L^2$ and~$L^6$ bounds and take the~$L^s$ norm in time, this gives
	\begin{equation*}
		\|u\|_{L_t^sL_x^m(Q_{2r}^+)}
		\le C\|u\|_{L^{10/3}(Q_{2r}^+)}^{1-\theta}
		\|\nabla u\|_{L^2(Q_{2r}^+)}^\theta\,.
	\end{equation*}
	Hölder's inequality, first in space and then in time, together with~\eqref{eq:scaled-energy}, yields
	\begin{align}
		\|u\cdot\nabla u\|_{L_s^qL_y^\kappa(Q_{2r}^+)}
		&\le C\|u\|_{L^{10/3} (Q_{2r}^+)}^{1-\theta}
		\|\nabla u\|_{L^2(Q_{2r}^+)}^{1+\theta}
		\notag\\
		&\le \varepsilon^{(1+\theta)/2}
		r^{3q(1-\theta)/10+q(1+\theta)/2}
		= C \varepsilon^{(1+\theta)/2} \,r\,.
		\label{eq:force-mixed}
	\end{align}

	By~\eqref{eq:exponents}, $\kappa=3q/(4q-2)$ and~$q\le\kappa<3$. The pair~$(u,\pi)$ solves the Stokes system with forcing~$-(u\cdot\nabla) u$ and zero trace on the flat face. The suitable weak solutions class implies~$u,\nabla u\in L^q(Q_1^+)$, and~$\pi \in L^q(Q_1^+)$
	 and~\eqref{eq:force-mixed} verify the other hypotheses of Lemma~\ref{lem:gain-stokes} with~$m=\kappa$. It gives
	\begin{align}
	 \begin{aligned}
	  \|\nabla \pi\|_{L_s^qL_y^\kappa(Q_r^+)}&\le C\bigl(\|u\cdot\nabla u\|_{L_s^qL_y^\kappa(Q_{2r}^+)}+\|\nabla u\|_{L_t^qL_x^q(Q_{2r}^+)} + \|\pi\|_{L_s^qL_y^q(Q_{2r}^+)}\bigr)\,\\
	  &\le C\bigl(\varepsilon^{(1+\theta)/2} \,r \,+  \, r^{5(1-\frac{q}{2})} \, \|\nabla u\|_{L_t^2L_x^2(Q_{2r}^+)} + 
	  \, r^{\frac{5-4q}{q}}\, \bigl(\iint_{Q_{2r}^+} x_3^{-\alpha}\,|\nabla \pi|^q \dd x \dd t\,\bigr)^{\frac1q}  \, \bigr)\\
	 &\le C \bigl(\varepsilon^{(1+\theta)/2} \,r \,+ \varepsilon^{(1+\theta)/2} \,r^{5-2q} \, + 
	\,\varepsilon^{\frac1q} \, r^{\frac{5-4q}{q}+1} \bigr)
	 \end{aligned}
		\label{eq:pressure-mixed}
	\end{align}

  The sum on the left of~\eqref{eq:wang-yang} becomes
	\begin{equation*}
		r^{-1/2}\|\nabla u\|_{L^2(Q_r^+)}
		+r^{-1}\|\nabla \pi\|_{L_t^qL_x^{\kappa}(Q_r^+)} \leq C\varepsilon^{1/2} \, r^{\frac{q-1}{2}}.
	\end{equation*}
 Let $C\varepsilon^{1/2}\le \varepsilon_q$, the criterion \ref{lemma:wang-yang} gives regularity at the origin, the translations give regularity at~$z$.
\end{proof}

\medskip
With Lemma \ref{lem:mass} at hands, we can prove Theorem \ref{thm:main-flat} through standard covering arguments. For the sake of conciseness, we omit the details.
The logarithmic upper limit gives~$\dim_{B}\mathcal{S}_\partial\le q$, for any $q>1$. Then take the infimum over the admissible exponents to obtain the bound~$1$.

\section{Curved boundary case}
Let~$\Omega$ is a bounded domain with $C^{1,1}$ boundaries in this subsection.
The main line of proof in the curved boundary case is similar as the upper half-spaces, but technical details are more complicated. We first establish the weighted-integrability for pressure in this case.

\subsection{The weighted integrability for pressure}\label{sec:weight}

Fix~$1<q<\min\{q_0,5/4\}$ and set~$\alpha=5-4q\in(0,1)$. We will show that~$d^{-\alpha}|\nabla\pi|^q$ can be integrated up to the boundary. Let~$f=-(u\cdot\nabla)u$,  $\zeta$ is a spatial cutoff function, which equal to 1 on $D_{\partial\Omega}$, a fixed compact neighborhood;  equal to 0 outside $\Omega$. In graph coordinates write~$h=x_3-\varphi(x')$. From the definition of $d(x)$, we know $h\le d(x)$ and along the vertical lines the cutoff velocity has zero trace at~$h=0$. Hardy's inequality on the half-line and Poincare's inequality give
\begin{align*}
 & \int_0^T \int_{\R^3} \zeta^2\frac{|u|^2}{d^2}\, \dd x \,\dd t
 =\int_0^T \int_\Omega \zeta^2\frac{|u|^2}{d^2}\, \dd x \,\dd t \le
 \int_0^T \int_{\partial\Omega}\int_{\varphi(x')}^{+\infty} \zeta^2\frac{|u|^2}{d^2}\,\dd x_3\,\dd x' \,\dd t\\
&\le\int_0^T\int_{\partial\Omega}\int_{0}^{+\infty} \zeta^2\frac{|u|^2(x',h+\varphi(x'),t)}{h^2}\,\dd h\,\dd x'\,
\dd t 
\le C\int_0^T\int_{\partial\Omega}\int_{0}^{+\infty} \left( |\partial_h u \zeta|^2+|\partial_h\zeta u|^2 \right) (x',h+\varphi(x'),t)\,\dd h\,\dd x'\,\dd t\\
&\le C \int_0^T \int_{\partial\Omega}\int_{\varphi(x')}^{+\infty} |\partial_3 u|^2 \,\dd h\,\dd x'\,\dd t + C \int_0^T \int_{\partial\Omega}\int_{\varphi(x')}^{+\infty} |u|^2 \,\dd h\,\dd x'\,\dd t \leq \int_0^T \int_\Omega |\nabla u|^2 \,\dd x\,\dd t <\infty.
\end{align*}
on the chart, with the portion away from the wall bounded by the local~$L^2$ norm. Thus~$|f|/d\in L^1$ on the smaller patch by Cauchy--Schwarz. On the same patch, $\|f\|_{5/4}\le\|u\|_{10/3}\|\nabla u\|_2$. Since~$q=\alpha+(1-\alpha)5/4$, H\"older's inequality gives
\begin{align*}\label{eq:wforce}
 &\int_0^T \! \!  \int_{\R^3} d^{-\alpha} \zeta^\alpha |u\cdot\nabla u|^q\,\dd x\,\dd t
\le \left(\int_0^T \! \! \int_{\Omega} \zeta |u\cdot\nabla u|/d\,\dd x\,\dd t\right)^\alpha
\left(\int_0^T \! \! \int_{\Omega} |u\cdot\nabla u|^{5/4}\,\dd x\,\dd t\right)^{1-\alpha}\\
&\le \left( \int_0^T \! \! \int_{\Omega} \zeta^2 \frac{|u|^2}{d^2}\,\dd x\,\dd t\right)^{\alpha/2} \left(\int_0^T \! \! \int_{\Omega}  |\nabla u|^2 \,\dd x\,\dd t \right)^{\alpha/2}
\left(\int_0^T \! \! \int_{\Omega} |u\cdot\nabla u|^{5/4}\,\dd x\,\dd t\right)^{1-\alpha}<\infty\,.
\end{align*}

Take the distance to~$\partial \Omega$ on both sides of the boundary and define the full-space weight by
\begin{equation*}
 w(x)=\min\{1,\dist(x,\partial \Omega)\}^{-\alpha}\,.
\end{equation*}
This is an~$A_q$ weight. For cubes of side~$\ell$ at distance at least~$\ell$ from~$\partial \Omega$, the weight is comparable to a constant on the cube. For a small cube close to the boundary, a graph chart on both sides gives~$\int w\le C\ell^{3-\alpha}$ on the cube by integrating the power~$|h|^{-\alpha}$ in the transverse direction. The dual power satisfies~$w^{-1/(q-1)}\le C\ell^{\alpha/(q-1)}$ there. The product of the two averages in the~$A_q$ condition is therefore bounded. For cubes of side bounded from below, use~$w^{-1/(q-1)}\le1$ and~$w-1\in L^1(\R^3)$, the latter following from the boundedness of~$\partial \Omega$ and~$\alpha<1$. On the patch where the two domains agree, after shrinking, the auxiliary weight and~$d^{-\alpha}$ are comparable.

Decompose $u$ into $u=v+h$ in $D_{\partial\Omega}\times (0,T)$, where $v$ and $h$ satisfy 
\begin{align*}
	\partial_t v-\Delta v+\nabla p_v=-\zeta^{\alpha/q} u\cdot\nabla u,\qquad \Div v=0\quad\text{in }\R^3 \times (0,T),
\end{align*}
and
\begin{align*}
	\partial_t h-\Delta h+\nabla H=0,\qquad \Div h=0\quad\text{in}  \, D_{\partial\Omega}\times (0,T),
\end{align*}
respectively.

Applying estimate \eqref{eq:global-weight-stokes} with $g=-u\cdot\nabla u$, $w=d^{-\alpha}$ and $q=p$, we get
\begin{equation*}
\int_0^T \int_{\Omega} d^{-\alpha}|\nabla  p_v |^q\,\dd x \, \dd t \leq 
\int_0^T \! \!  \int_{\R^3} d^{-\alpha} \zeta^\alpha |u\cdot\nabla u|^q\,\dd x\,\dd t.
\end{equation*}

On the $D_{\partial\Omega}$ where~$\chi=1$, the pair~$(h,H)$ solves the homogeneous Stokes system with zero wall trace. Its velocity and pressure belong to~$L^q$ by the energy bounds, the pressure hypothesis, and the preceding estimates. By~\eqref{eq:gain-weight-stokes}, $\nabla H\in L_t^qL_x^m$ on a smaller cylinder for every finite~$m\ge q$, where~$H=\pi-p_v$. Choose~$m>q/(1-\alpha)$. On its smaller bounded subset $D^{\prime}_{\partial\Omega} \subset D_{\partial\Omega}$,
\begin{equation*}
 \int_{D^{\prime}_{\partial\Omega}} d^{-\alpha}|\nabla H|^q\,\dd x
 \le \|\nabla H\|_{L^m(D^{\prime}_{\partial\Omega})}^q
      \left(\int_{D^{\prime}_{\partial\Omega}} d^{-\alpha m/(m-q)}\,\dd x\right)^{1-q/m}\,.
\end{equation*}
The distance power is integrable because~$\alpha m/(m-q)<1$. Integrating in time and adding the forced pressure estimate proves the weighted estimate for~$\nabla\pi$.

 Thus there is a bounded relatively open neighborhood~$D^{\prime}_{\partial\Omega}$ of~$\partial\Omega$ in~$\overline\Omega$, on which
\begin{equation}\label{eq:mass}
\int_0^T \int_{D^{\prime}_{\partial\Omega}}
 \bigl(|u|^{10/3}+|\nabla u|^2+d^{-\alpha}|\nabla\pi|^q\bigr)\,\dd x\,\dd t<+\infty.
\end{equation}
This weighted integrability involving gradient pressures play the key role in proof of Theorem \ref{thm:main-curved}.

\subsection{A one-scale criterion at the curved boundaries}\label{sec:criterion}

Define the exponents~$\kappa,s$ by
\begin{equation}\label{eq:exponents}
 \frac2q+\frac3\kappa=4,\qquad
 \frac{1}{\kappa^*}=\frac1\kappa-\frac13\,.
\end{equation}
In the range under consideration, $1<q<\kappa<3/2$ and~$\kappa^*>2$. For a boundary cylinder let
\begin{equation}\label{eq:Y}
 Y_z(r)=r^{-2/3}\|u\|_{L^3(\tilde{Q}_r(z))}
    +r^{-1}\|\nabla\pi\|_{L_t^qL_x^\kappa(\tilde{Q}_r(z))}\,.
\end{equation}
Under the Navier--Stokes rescaling by~$r$, these are the two norms on the normalized cylinder. The pressure factor follows from~$2/q+3/s=3$.

\begin{proposition}\label{prop:criterion}
 There are~$r_*>0$ and~$\varepsilon_*>0$, such that whenever a boundary cylinder has~$r<r_*$,
\begin{equation*}
 Y_z(r)\le\varepsilon_*\quad\Longrightarrow\quad z\text{ is regular}\,.
\end{equation*}
\end{proposition}

\begin{remark}
	Actually, we can replace  $r^{-1}\|\nabla\pi\|_{L_t^qL_x^s(\tilde{Q}_r(z))}$ with $r^{-1}\|\pi-[\pi]_{r,z}\|_{L_t^qL_x^s(\tilde{Q}_r(z))}$ in the above Proposition.
\end{remark}

\begin{proof}
	
\emph{Step1. Decay at boundary centers.}

Normalize a boundary cylinder to~$\tilde{Q}_1$, set~$Y=Y_0(1)\le 1$.
Take a cutoff~$\chi$ equal to one on~$\tilde{Q}_{1/2}$ and vanishing near the spherical side and the bottom time of~$\tilde{Q}_1$. Set~$A=\|\chi u\|_{L_t^\infty L_x^2(Q_1)}$ and~$E=\|\chi\nabla u\|_{L^2(Q_1)}$. Test the local energy inequality~\eqref{eq:energy-class} with~$\chi^2$. The cutoff and convective terms are bounded by~$CY^2_0(1)$ and~$CY^3_0(1)$. For the pressure term, $s'=s/(s-1)<2$ and~$\nabla(\chi^2)=2\chi\nabla\chi$, so
\begin{equation*}
 \iint_{\tilde{Q}_1}|p|\,|\chi u|\,|\nabla\chi|\,\dd x\,\dd t
 \le C \|p\|_{L_t^1L_x^s(\tilde{Q}_1)}A
 \le CY_0(1)A\,.
\end{equation*}
Taking the essential supremum for the terminal energy and letting the terminal time tend to the top for the dissipation gives~$A^2+E^2\le C(Y_0(1)^2+Y_0(1)^3+Y_0(1) A)\le C(Y_0(1)^2+Y_0(1) A)$, due to $Y_0(1)\leq 1$. Young's inequality and the interpolation~$\|u(t)\|_{L^{10/3}(D_{1/2})}\le\|u(t)\|_{L^2(D_{1/2})}^{2/5}\|u(t)\|_{L^6(D_{1/2})}^{3/5}$ yield $\|u\|_{L^{10/3}(\tilde{Q}_{1/2})}\le A+E$, thus
\begin{equation}\label{eq:energy}
 \|u\|_{L_t^\infty L_x^2(\tilde{Q}_{1/2})}
 +\|\nabla u\|_{L^2(\tilde{Q}_{1/2})}
 +\|u\|_{L^{10/3}(\tilde{Q}_{1/2})}\le CY_0(1)\,.
\end{equation}

Decompose $u$ into $u=v+h$, where $v$ and $h$ satisfy 
\begin{align*}
	\partial_t v-\Delta v+\nabla p_v=-\chi^2 u\cdot\nabla u,\qquad \Div v=0\quad\text{in }\R^3 \times (0,T),
\end{align*}
and
\begin{align*}
	\partial_t h-\Delta h+\nabla H=0,\qquad \Div h=0\quad\text{in}~ \tilde{Q}_{1/2},
\end{align*}
 $v$ a velocity with zero trace on the boundary. 
 
 Put $g=-\chi(u\cdot\nabla u)$, apply global stokes estimates \eqref{eq:global-stokes}, we get
\begin{align}\label{eq:v-L^q}
&\|v\|_{L_t^qW_x^{2,q}(\tilde{Q}_{1/2})}+\|\partial_t v\|_{L_t^qL_x^q (\tilde{Q}_{1/2})}
+\|\nabla p_v\|_{L_t^qL_x^q(\tilde{Q}_{1/2})} \\
&\leq \|v\|_{L_t^qW_x^{2,q}(\R^3\times (0,T))}+\|\partial_t v\|_{L_t^qL_x^q (\R^3\times (0,T))}
+\|\nabla p_v\|_{L_t^qL_x^q(\R^3\times (0,T))}\\
&\leq C_{q} \, \|\chi^2 \, u\cdot\nabla u \|_{L_t^qL_x^q(\R^3\times (0,T))}
\leq C_{q} \, \|\chi \, u\cdot\nabla u \|_{L_t^qL_x^\kappa(\R^3\times (0,T))}
 \le C_{q}Y^2_0(1).
\end{align}

 At the other endpoint, $3/10+1/2=4/5$ gives $\|g\|_{L^{5/4}}\le\|v\|_{L^{10/3}}\|\nabla v\|_{L^2}$. 
 
Set $\theta_q=5(1-1/q)\in(0,1)$. Since
\begin{equation*}
	\frac1q=1-\theta_q+\frac45\theta_q,\qquad
	\frac1\kappa=\frac23(1-\theta_q)+\frac45\theta_q,
\end{equation*}
interpolating the spatial norms at each time and then applying H\"older's inequality in time yields
\begin{equation}\label{eq:convection}
	\|\chi^2(u\cdot\nabla)u\|_{L_t^qL_x^\kappa (\R^3\times (0,T))}
	\le\|(u\cdot\nabla)u\|_{L_t^qL_x^\kappa (\tilde{Q}_{1/2})}
	\le C\|v\|_{L^{10/3}(\tilde{Q}_{{1/2}})}^{\theta_q}
	\|\nabla v\|_{L^2(\tilde{Q}_{{1/2}})}^{2-\theta_q} \le CY^2_0(1)\,.
\end{equation}

The global Stokes estimates Lemma \ref{eq:global-stokes} gives
\begin{align*}
 &\|\partial_t v\|_{L_t^qL_x^\kappa(\tilde{Q}_{1/2})}
+\| v\|_{L_t^qW_x^{2,\kappa}(\tilde{Q}_{1/2})} +\|\nabla p_v\|_{L_t^qL_x^\kappa(\tilde{Q}_{1/2})}\\ 
&\le \|\partial_t v\|_{L_t^qL_x^\kappa(\R^3\times (0,T))}+ \| v\|_{L_t^qW_x^{2,\kappa}(\R^3\times (0,T))}+\|\nabla p_v\|_{L_t^qL_x^\kappa(\R^3\times (0,T))}
 \le CY^2_0(1)\,.
\end{align*}

The remainder~$(h,H)=(u-v,p-p_v)$ is a homogeneous Stokes pair on~$\tilde{Q}_{\theta}$ with zero boundary trace. 

H\"older's inequality directly derives 
\begin{align}\label{eq:u-L^q}
	\|u\|_{L^q(\tilde{Q}_{1/2})}+\|\pi\|_{L^q(\tilde{Q}_{1/2})}
	\le \theta^{5(1-\frac q3)} \|u\|_{L^3(\tilde{Q}_{1/2})}+ \theta^{3(1-\frac q\kappa)} \|\pi\|_{L_t^qL_x^\kappa (\tilde{Q}_{1/2})}
	\le CY_0(1)
\end{align}

Combining \eqref{eq:v-L^q} with \eqref{eq:u-L^q}, \, yields
$\|h\|_{L^q(\tilde{Q}_{1/2})}+\|H\|_{L^q(\tilde{Q}_{1/2})}\le CY_0(1)$. 

By Lemma \ref{lem:gain-stokes}, on~$\tilde{Q}_{\theta}$ we have
\begin{equation*}
 \|h\|_{L_t^qW_x^{2,m}(\tilde{Q}_{\theta})}+\|\partial_t h\|_{L_t^qL_x^m(\tilde{Q}_{\theta})}
 +\|\nabla H\|_{L_t^qL_x^m(\tilde{Q}_{\theta})}\le C_{q,m}Y_0(1)
\end{equation*}
for each finite~$m\ge q$. Choose~$m>s$ with~$\sigma=2-2/q-3/m>0$ and fix~$0<\gamma<\min\{1,\sigma\}$. The mixed-norm parabolic embedding up to the boundary, proved in Appendix~\ref{app:embedding}, gives~$\|h\|_{C^\gamma_{\rm par}(\overline{\tilde{Q}_{\theta}})}\le CY_0(1)$. Its continuous boundary values vanish by the trace condition.

For~$0<\theta<1/2$, this vanishing gives~$|h|\le CY\theta^\gamma$ in~$\tilde{Q}_{\theta}$. 
\begin{equation*}
	\theta^{-2/3}\|h\|_{L^3(\tilde{Q}_{\theta})}\le CY_0(1)\theta^{1+\gamma}.
\end{equation*}

For the homogeneous pressure $H$, Poincar\'e and spatial H\"older on~$D_\theta$ give
\begin{equation*}
 \|\nabla H\|_{L_t^qL_x^\kappa(\tilde{Q}_\theta)}
 \le C\theta^{3/s-3/m}\|\nabla H\|_{L_t^qL_x^m(Q_{1/2})}
 \le CY_0(1)\theta^{1+\sigma}\,.
\end{equation*}
Here~$3/\kappa-3/m=1+\sigma$. For the forced velocity, use~$v=u-h$ and~\eqref{eq:energy} to obtain~$\|v\|_{L^{10/3}(Q_{1/2})}\le CY_0(1)$. Interpolation with its~$L^q$ bound gives~$\|v\|_{L^3(Q_{1/2})}\le CY^{1+\lambda}_0(1)$, where
\begin{equation*}
 \lambda=\frac{1/3-3/10}{1/q-3/10}\in(0,1)\,.
\end{equation*}
The forced pressure bound $p_v$ give~$\|\nabla p_v\|_{L_t^qL_x^s(Q_\theta)}\le CY^2_0(1)$. 

Combining the four contributions, we have

\begin{equation}\label{eq:onestep}
 \begin{aligned}
  Y_0(\theta)&\le C\bigl(\theta^{1+\gamma}Y_0(1)+\theta^{-2/3}Y^{1+\lambda}_0(1)
 +\theta^{-1}Y^2_0(1)\bigr)\,\\
 &\le\bigl(C\theta^{1+\gamma}+C\theta^{-2/3}Y^{\lambda}_0(1)
 +C\theta^{-1}Y_0(1) \bigr) Y_0(1)
 \end{aligned}
\end{equation}

Fix~$0<\beta<\gamma$. Choose~$\theta_0$ so that~$C\theta_0^{\gamma-\beta}\le1/2$, then choose~$\varepsilon\in(0,1]$ sufficiently small, so that
\begin{equation*}
 C\bigl(\theta_0^{-2/3}\varepsilon^{\lambda}
                       +\theta_0^{-1}\varepsilon\bigr)
 \le\tfrac12\theta_0^{1+\beta}\,.
\end{equation*}
Then we get $Y_0(\theta_0 )\le\theta_0^{1+\beta}Y_0(1)$.
Rescaling~\eqref{eq:onestep} gives~$Y_z(\theta_0 r)\le\theta_0^{1+\beta}Y_z(r)$ for~$Y_z(r)\le\varepsilon$. Using induction arguments, one can prove for any $n\in \mathbb{R} $, 
\begin{equation*}
Y_z(\theta_0^n  r)\le\theta_0^{(1+\beta)n}Y_z(r)
\end{equation*}

This estimate iterates because every smaller-scale value stays below the same threshold. For~$\theta_0^{j+1} <\theta\le\theta_0^j $, the velocity norm is bounded by restriction from~$Q_{\theta^j r}(z)$, while the pressure norm is bounded by restriction and~\eqref{eq:mean}. The ratios of the normalizing factors are bounded by~$2/\theta$. Consequently,
\begin{align*}
Y_z(\theta r)\leq \dfrac{\theta_0^j}{\theta} \, Y_z(\theta_0^j r)\le \theta^{-1} \, Y_z(\theta_0^j r) \le \theta_0^{-1} \theta_0^{(1+\beta)j} \, Y_z(r) \le \theta_0^{-1} \theta^{(1+\beta)j} \, Y_z(r)
\end{align*}

\begin{equation}\label{eq:allscales}
 Y_z(r)\le C(r/\rho)^{1+\beta}Y_z(\rho),\qquad 0<r\le \rho\,.
\end{equation}

\vspace{0.2cm}
\noindent\emph{ Step 2. From boundary decay to regularity.}

In the initial unit coordinates,  for any boundary center~$\widehat z=(\widehat x,\widehat t)$ with~$|\widehat x|<1/4$ and~$-1/16<\widehat t\le0$, we know $\tilde{Q}_{\frac12}(\widehat z)\subset \tilde{Q}_1$. Restriction and~\eqref{eq:mean} give~$Y_{\widehat z}(1/2)\le4Y_0(1)$. If~$Y_0(1)\le\varepsilon/4$, \eqref{eq:allscales} thus yields
\begin{equation}\label{eq:nearcenters}
 Y_{\widehat z}(\rho)\le CY_0(1)\rho^{1+\beta},\qquad 0<\rho\le1/2\,.
\end{equation}

Consider any a point~$(x,t)\in \tilde{Q}_{1/32}$ and set~$\delta=d(x)$ in the unit coordinates. Let~$x_b$ be a nearest boundary point and choose~$t_*$ with~$0<t_*-t<\min\{-t/2,\delta^2/32\}$. The center~$z_b=(x_b,t_*)$ is in the range of~\eqref{eq:nearcenters} and~$4\delta\le1/2$, then we have
\begin{equation*}
 Q_{\delta/2}(x,t_*)\subset \tilde{Q}_{3\delta}(z_b)
 \subset \tilde{Q}_{4\delta}(z_b),\qquad
 Y_{z_b}(4\delta)\le CY_0(1)\delta^{1+\beta}\,.
\end{equation*}
Also, $(x,t)$ lies strictly inside~$Q_{\delta/2}(x,t_*)$. 
Define 
\begin{align*}
U_{\delta/2}(y,s)=\frac\delta 2 u\big(\frac{\delta^2}{4} s+t_*, \, \frac{\delta}{2} y+x \big),\quad P_{\delta/2}(y,s)= \frac{\delta^2}{4} \pi\big(\frac{\delta^2}{4} s+t_*, \, \frac{\delta}{2} y+x \big)
\end{align*}
By the scaling invariant, we have 
\begin{align*}
\|U_{\delta/2}\|_{L^3 ( Q_1 )}+ \|P_{\delta/2}\|_{L_s^qL_y^{\kappa^*} (Q_1)} 
&\le \|U_{\delta/2}\|_{L^3 ( Q_1 )}+ \|\nabla_y P_{\delta/2}\|_{L_s^qL_y^{\kappa} (Q_1)}\\
& =({\delta /2})^{-2/3}\|u\|_{L^3 ( Q_{\delta/2}(x,t_*) )}+ ({\delta /2})^{-1}\|\nabla \pi\|_{L_s^qL_y^{\kappa} ( Q_{\delta/2}(x,t_*) )}\\
&\le ({4\delta })^{-2/3}\|u\|_{L^3 (\tilde{Q}_{4\delta}(z_b))}+  ({4\delta})^{-1}\|\nabla\pi\|_{L_s^qL_y^{\kappa} (\tilde{Q}_{4\delta}(z_b))}
\le CY_0(1)\delta^{1+\beta}.
\end{align*}

Since the pair $(\,U_{\delta/2}, \, P_{\delta/2})$ is a suitable weak solutions in $Q_1$, 
arguing like  in the the local energy estimate~\eqref{eq:energy},   one has the bound
\begin{equation}\label{eq:interiorenergy}
 \|U_{\delta/2}\|_{L_t^\infty L_x^2(Q_{1/2})}+\|U_{\delta/2}\|_{L_t^2H_x^1(Q_{1/2})}
 +\|P_{\delta/2}\|_{L_t^qL_x^s (Q_{1/2})}
 \le CY_0(1)\delta^{1+\beta}.
\end{equation}

We apply the interior regularity criterion Lemma \ref{subcritical-reqularity}. To verify its mixed-norm requirement, take its pressure exponents~$\zeta_t=1+\delta_t$ and~$\zeta_x=2-\delta_x$, where~$0<\delta_t<q-1$ is sufficiently small and~$\delta_x=\delta_t/10$. Then~$\zeta_t<q, ~ \zeta_x<\kappa^*$ and~$3/\zeta_x+2/\zeta_t=7/2-\delta_0$ with~$\delta_0>0$ small, as in~\cite[equations~(2.9)--(2.10)]{albritton-barker-prange}. For the conjugates~$\xi_t,\xi_x$, one has~$\xi_t>2, ~ 2<\xi_x<6$ and
\begin{equation*}
 \frac1{\xi_t}\ \ge\ \frac{3}{2}\left(\frac12-\frac1{\xi_x}\right).
\end{equation*}
Thus the spatial interpolation between~$L_x^2$ and~$L_x^6$, the Sobolev embedding of~$H^1$ on the interior ball, and finite time measure give~$\|U_{\delta/2}\|_{L_t^{\xi_t}L_x^{\xi_x}(Q_{1/2})}+\|P_{\delta/2}\|_{L_t^{\zeta_t}L_x^{\zeta_x}(Q_{1/2})} \le CY_0(1)\delta^{1+\beta}$. H\"older's inequality on the bounded cylinder gives the same bound for~$\|P_{\delta/2}\|_{L_t^{\zeta_t}L_x^{\zeta_x}}$.

Choose~$\varepsilon_*$ small enough that~$Y_0(1)\le\varepsilon_*$ implies both the neighboring wall estimate and the smallness required in the interior criterion. That criterion gives~$\|U_{\delta/2}\|_{L^\infty(Q_{1/4})}\le CY_0(1)\delta^{1+\beta}$. After rescaling back, we get $|u(x,t)|\le CY_0(1)\delta^\beta$  on $Q_{\delta/8}$. so~$u\in L^\infty(Q_{1/32})$.The interior continuous representatives agree on their overlaps since they agree almost everywhere. Then we finish the proof.
\end{proof}

\bigskip
With one-scale regularity criterion Proposition \ref{prop:criterion} at hand, along the main line of proof of Proposition 6.1 in \cite{wang-yang}, we can prove following the one-scale regularity criterion in bounded $C^{1,1}$ domain.
For sake of conciseness, we omit the details of proof. This play an important role in the proof of Theorem \ref{thm:main-curved}.

\begin{proposition}\label{prop:criterion-grad-q-p}
There exists an absolute positive constant $\ep_*$, suppose that $(u, \pi)$ is a suitable weak solution to the Navier--Stokes equations in $\tilde{Q}_1$, such that $z=0$ is a regular point if
\begin{equation*}
	\|u\|_{L^{s,p}(\tilde{Q}_1)} +\|\nabla\pi\|_{L^{q,\kappa}(\tilde{Q}_1)} \le\varepsilon_*\quad\Longrightarrow\quad z\text{ is regular}\,.
\end{equation*}
for some $s, \, p$ satisfying $2\leq 2/s+3/p^* <3$ and $1\leq s,\,p\leq\infty$.
\end{proposition}

\begin{remark}
	In the proof of Theorem \ref{thm:main-curved}, we adopt the spacial case above theorem when $s=2, \, p=2$, 
\end{remark}

The Poincar\'e--Sobolev inequality guarantees Proposition \ref{prop:criterion-grad-q-p} follows from the next Proposition.

\begin{proposition}\label{prop:criterion-q-p}
There exists an absolute positive constant $\ep_*$, suppose that $(u, \pi)$ is a suitable weak solution to the Navier--Stokes equations in $\tilde{Q}_1$, such that $z=0$ is a regular point if
	\begin{equation*}
		\|u\|_{L^{s,p^*}(\tilde{Q}_1)} +\|\nabla\pi\|_{L^{q,\kappa}(\tilde{Q}_1)} \le\varepsilon_*\quad\Longrightarrow\quad z\text{ is regular}\,.
	\end{equation*}
for some $s, \, p^*$ satisfying $1\leq 2/s+3/p^* <2$ and $1\leq s,\,p^*\leq\infty$.
\end{proposition}

\subsection{The proof of  Theorem \ref{thm:main-curved}}

The following one-scale weighted regularity criterion play the fundamental role in proof of Theorem \ref{thm:main-curved}. Its proof is similar as the counterpart in the half-spaces case, so we omit the details.
\begin{proposition}\label{lem:massthreshold}
	For the fixed~$q$, there are~$r_0>0$ and~$\varepsilon_0>0$ such that if $(u,\pi)$ is a boundary suitable weak solution, $z_0$ is a boundary space-time point, satisfies
	\begin{equation}\label{eq:key-pro}
		\iint_{\tilde{Q}_r(z_0)}
		\bigl(|u|^{10/3}+|\nabla u|^2+d^{-\alpha}|\nabla\pi|^q\bigr)\,\dd x\,\dd t \leq \varepsilon_0 r^q
	\end{equation}
	with~$r<r_0$, then $z_0$ is regular. Here $d(x)=\min\{1,\dist(x,\partial G)\}, ~ \alpha=5-4q.$
\end{proposition}

\bigskip
Now, we can prove the Theorem \ref{thm:main-curved} via Proposition \ref{lem:massthreshold} by the standard covering arguments.

\appendix
\section{Parabolic embedding on a graph patch}\label{app:embedding}

We give the embedding used in the decay argument. With~$1<q,m<\infty$ let~$v\in L_t^qW_x^{2,m}$, $\partial_tv\in L_t^qL_x^m$, on a wall cylinder. On a fixed smaller cylinder the function has a representative in~$C^\gamma_{\rm par}$ up to the wall and top time whenever~$0<\gamma<1$ and~$2/q+3/m+\gamma<2$. Its norm is bounded by the sum of the two input norms. Here~$C^\gamma_{\rm par}$ uses the metric~$d_p$.

Multiply by a spatial cutoff away from the artificial spherical boundary, straighten the wall by the graph shear, and extend across the flat plane. For negative normal coordinate~$h$, the extension of a function~$v$ is~$3v(y',-h)-2v(y',-2h)$ in the straightened coordinates. The values and the first normal derivatives match at~$h=0$, so the extension is bounded on~$W^{2,m}$ and~$L^m$. The~$C^{1,1}$ shear and its inverse preserve these bounds. The extension is independent of time and therefore also bounded on the time-derivative space. With a cutoff near the bottom time, denote the resulting full-space function by~$\widetilde v$ and set~$G=\partial_t\widetilde v-\Delta\widetilde v$. Then~$G\in L_t^qL_x^m$ and~$\widetilde v$ is the causal convolution of~$G$ with the heat kernel.

Write~$K_a$ for the heat kernel at age~$a>0$, $m'=m/(m-1)$, and~$A=3/(2m)$. The kernel and its spatial derivative satisfy~$\|K_a\|_{m'}\le Ca^{-A}$ and~$\|\nabla K_a\|_{m'}\le Ca^{-A-1/2}$. It follows that
\begin{equation*}
 \|K_a(\cdot+\ell)-K_a\|_{m'}\le C|\ell|^\gamma a^{-A-\gamma/2}\,.
\end{equation*}
H\"older's inequality in time applies to the last power because~$A+\gamma/2<1-1/q$. For a time increment~$\Delta>0$, the convolution terms of age at most~$\Delta$ are bounded by~$C\Delta^{1-1/q-A}\|G\|_{L_t^qL_x^m}$. For older terms, the bound~$\|\partial_a K_a\|_{m'}\le Ca^{-A-1}$ gives
\begin{equation*}
 \|K_{a+\Delta}-K_a\|_{m'}\le C\Delta^{\gamma/2}a^{-A-\gamma/2}\qquad(a\ge\Delta).
\end{equation*}
Another application of time H\"older proves the time modulus of order~$\gamma/2$. The kernel bound without differences also gives the uniform norm bound. These estimates hold on the bounded time interval and give the extension by continuity to the top time. For a zero-trace velocity the continuous representative has zero wall values, by agreement with the Sobolev trace at almost every time and continuity.


\begin{thebibliography}{9}

\bibitem{albritton-barker-prange}
D.~Albritton, T.~Barker, and C.~Prange,
\emph{Localized smoothing and concentration for the Navier--Stokes equations in the half space},
J. Funct. Anal. \textbf{284} (2023), no.~1, 109729.


\bibitem{chen-liang-tsai}
H.~Chen, S.~Liang, and T.-P.~Tsai,
\emph{The local regularity theory for the Stokes and Navier--Stokes equations near the curved boundary},
Adv. Math. \textbf{502} (2026), 111192.


\bibitem{choe-yang}
H.~J. Choe and M.~Yang,
\emph{The Minkowski dimension of boundary singular points in the Navier--Stokes equations},
J. Differential Equations \textbf{267} (2019), 4705--4718.


\bibitem{froehlich}
A.~Fr\"ohlich,
\emph{The Stokes operator in weighted $L^q$-spaces II: Weighted resolvent estimates and maximal $L^p$-regularity},
Math. Ann. \textbf{339} (2007), 287--316.

\bibitem{[Falconer]}
K. Falconer,
Fractal Geometry: Mathematical Foundations and Applications (New York: Wiley) 1990.

\bibitem{wang-yang}
Y.~Wang and M.~Yang,
\emph{Improved bounds for box dimensions of potential singular points to the Navier--Stokes equations},
Nonlinearity \textbf{32} (2019), 4817--4833.


\bibitem{sss}
G. A. Seregin, T. N. Shilkin and V. A. Solonnikov,
\emph{Boundary partial regularity for the Navier--Stokes equations},
Zap. Nauchn. Sem. POMI \textbf{310} (2004), 158--190. English translation in
J. Math. Sci. (N.Y.) \textbf{132} (2006), 339--358.


\bibitem{breit}
D. Breit,
\emph{Partial boundary regularity for the Navier--Stokes equations in irregular domains},
J. Funct. Anal. \textbf{289} (2025), 111188.

\bibitem{wangleyang}
L. Wang,
\emph{Vanishing boundary geometry and critical pressure compactness for the three-dimensional Navier--Stokes equations},
Open Transport \textbf{1} (2026), 20260036.


\bibitem{scheffer77}
V. Scheffer,
\emph{Hausdorff measure and the Navier--Stokes equations},
Comm. Math. Phys. \textbf{55} (1977), 97--112.


\bibitem{ckn}
L. Caffarelli, R. Kohn and L. Nirenberg,
\emph{Partial regularity of suitable weak solutions of the Navier--Stokes equations},
Comm. Pure Appl. Math. \textbf{35} (1982), 771--831.


\bibitem{lin98}
F.-H. Lin,
\emph{A new proof of the Caffarelli--Kohn--Nirenberg theorem},
Comm. Pure Appl. Math. \textbf{51} (1998), 241--257.


\bibitem{choelewis}
H. J. Choe and J. L. Lewis,
\emph{On the singular set in the Navier--Stokes equations},
J. Funct. Anal. \textbf{175} (2000), 348--369.


\bibitem{renwangwu}
W. Ren, Y. Wang and G. Wu,
\emph{Remarks on the singular set of suitable weak solutions for the three-dimensional Navier--Stokes equations},
J. Math. Anal. Appl. \textbf{467} (2018), 807--824.

\bibitem{leiren}
Z. Lei and X. Ren,
\emph{Quantitative partial regularity of the Navier--Stokes equations and applications},
Adv. Math. \textbf{445} (2024), 109654.


\bibitem{kukavica}
I. Kukavica,
\emph{The fractal dimension of the singular set for solutions of the Navier--Stokes system},
Nonlinearity \textbf{22} (2009), 2889--2900.


\bibitem{kukavicapei}
I. Kukavica and Y. Pei,
\emph{An estimate on the parabolic fractal dimension of the singular set for solutions of the Navier--Stokes system},
Nonlinearity \textbf{25} (2012), 2775--2783.

\bibitem{kohyang}
Y. Koh and M. Yang,
\emph{The Minkowski dimension of interior singular points in the incompressible Navier--Stokes equations},
J. Differential Equations \textbf{261} (2016), 3137--3148.

\bibitem{wangwu}
Y. Wang and G. Wu,
\emph{On the box-counting dimension of the potential singular set for suitable weak solutions to the 3D Navier--Stokes equations},
Nonlinearity \textbf{30} (2017), 1762--1772.


\bibitem{hewangzhou}
C. He, Y. Wang and D. Zhou,
\emph{New \(\varepsilon\)-regularity criteria of suitable weak solutions of the 3D Navier--Stokes equations at one scale},
J. Nonlinear Sci. (2019).





\bibitem{luchiren}
Y. Lu, R. Chi and W. Ren,
\emph{An \(\varepsilon\)-regularity criterion at one scale for 3-D Navier--Stokes equations and improved upper bound on the box dimension of the interior singular set},
Preprint, 2026.
\arxiv{2610.17569}.



\bibitem{scheffer82}
V. Scheffer,
\emph{Boundary regularity for the Navier--Stokes equations in a half-space},
Comm. Math. Phys. \textbf{85} (1982), 275--299.


\bibitem{seregin02}
G. A. Seregin,
\emph{Local regularity of suitable weak solutions to the Navier--Stokes equations near the boundary},
J. Math. Fluid Mech. \textbf{4} (2002), 1--29.


\bibitem{gkt}
S. Gustafson, K. Kang and T.-P. Tsai,
\emph{Regularity criteria for suitable weak solutions of the Navier--Stokes equations near the boundary},
J. Differential Equations \textbf{226} (2006), 594--618.


\bibitem{choe15}
H. J. Choe,
\emph{Boundary regularity of suitable weak solution for the Navier--Stokes equations},
J. Funct. Anal. \textbf{268} (2015), 2171--2187.


\bibitem{kimkim}
J. Kim and M. Kim,
\emph{Local regularity of the Navier--Stokes equations near the curved boundary},
J. Math. Anal. Appl. \textbf{363} (2010), 161--173.


\bibitem{albrittonbarker}
D. Albritton and T. Barker,
\emph{Localised necessary conditions for singularity formation in the Navier--Stokes equations with curved boundary},
J. Differential Equations \textbf{269} (2020), 7529--7573.


\bibitem{breitmoving}
D. Breit,
\emph{Partial boundary regularity for the Navier--Stokes equations in time-dependent domains},
J. Differential Equations (2025), 113299.


\bibitem{baekangkim}
H.-O. Bae, K. Kang and M. Kim,
\emph{Local regularity criteria of the Navier--Stokes equations with slip boundary conditions},
J. Korean Math. Soc. \textbf{53} (2016), 597--621.





\bibitem{robinsonsadowski}
J. C. Robinson and W. Sadowski,
\emph{On the dimension of the singular set of solutions to the Navier--Stokes equations},
Comm. Math. Phys. \textbf{309} (2012), 497--506.



\end{thebibliography}
\end{document}